\documentclass[11pt,oneside,reqno]{amsart}

\usepackage{graphicx}
\usepackage{tikz-cd}
\usepackage{mathtools}
\usepackage{amsfonts}
\usepackage{amscd,amsmath}
\usepackage{amssymb}
\usepackage{setspace}
\usepackage{blindtext}
\usepackage{graphicx}
\usepackage{xfrac}
\usepackage{amsmath}
\usepackage[normalem]{ulem}

\usepackage{gastex}
\usepackage{longtable}
\usepackage{lscape}
\usepackage{tabularx}
\usepackage{multicol}
\usepackage{verbatim}
\usepackage{multirow}
\usepackage{epsfig, graphics,graphicx}
\usepackage{geometry}
\usepackage{amscd}
\usepackage{xcolor}
\usepackage{hyperref}
\usepackage[utf8]{inputenc}
\usepackage{mathrsfs}

\usepackage{amssymb,amsmath,amsthm, verbatim, calc}
\numberwithin{equation}{section}
\usepackage[english]{babel}

\definecolor{armygreen}{rgb}{0.29, 0.33, 0.13}
\definecolor{darkgreen}{rgb}{0.0, 0.2, 0.13}

\newtheorem{theorem}{Theorem}[section]
\newtheorem{proposition}[theorem]{Proposition}
\newtheorem{lemma}[theorem]{Lemma}
\theoremstyle{definition}
\newtheorem{definition}[theorem]{Definition}

\theoremstyle{remark}
\newtheorem{remark}[theorem]{Remark}

\numberwithin{equation}{section}

\begin{document}

\title[Approximation and dimension results for Set-valued fractal functions on SG]{Approximation and dimension results for Set-valued fractal functions on the Sierpi\'nski gasket}


\author{Himanshu Kumar}
\address{Department of Applied Sciences, IIIT Allahabad, Prayagraj, Uttar Pradesh, India, 211015 }
\email{himanshumath1507@gmail.com}

\author{Asheesh Kumar Yadav}
\address{Department of Mathematics, Aligarh Muslim University, Aligarh, Uttar Pradesh, India, 202002 }
\email{asheeshyadav7057@gmail.com}

\author{Hajer Jebali}
\address{Analysis, Probability and Fractals Laboratory LR18ES17\\ Department of Mathematics, Faculty of Sciences of Monastir, University of Monastir, 5000-Monastir, Tunisia}
\email{hajer.jebali@fsm.rnu.tn}






 
\begin{abstract}
In this work, we initiate the investigation of set-valued fractal interpolation on the Sierpi\'nski gasket by constructing fractal functions associated with finite data subsets. These functions are then used to approximate and investigate the structure of set-valued mappings defined in this fractal domain. Subsequently, our results confirm the existence and uniqueness of a Borel probability measure invariant under an associated iterated function system, supported on the graph of the set-valued fractal function. Moreover, we derive upper and lower bounds for the Hausdorff dimension of the graphs of the constructed set-valued fractal functions.
\end{abstract}

\maketitle



\section{INTRODUCTION AND  PRELIMINARIES}

Fractal geometry offers an effective way for modeling complex, irregular, and self-similar structures found in various branches of science. In this context, fractal functions have received considerable attention in recent decades for their ability to model self-similar phenomena. One significant development in this area is the theory of fractal interpolation functions (FIFs), introduced by Barnsley \cite{MF2, MF1}, and constructed through the iterated function system (IFS) \cite{JH}, as a method to interpolate a given set of finite data. Subsequently, Navascu\'es introduced $\alpha$-fractal functions, which extend classical fractal interpolation by incorporating a scaling parameter to construct self-referential functions on compact intervals \cite{M1, M2}. This concept has generated substantial interest and undergone significant development \cite{GVS, GVS1, JA25, AHSB}. Over the years, many researchers have made significant contributions to the development of fractal interpolation theory, enriching its mathematical foundations and broadening its applicability \cite{AJ23, AJ, Mas1, Mas2}. Through various analytical, dimensional, and constructive approaches, these works have advanced the understanding of self-referential structures, convergence behavior, and approximation properties of fractal functions \cite{Jebali25a, SR, S}. Recent and interesting works on fractal functions in Lebesgue spaces defined through invariant measures and some of their applications in finance can be found in Kumar et al. \cite{ASB} and Lal et al. \cite{RSP}.

Originally defined on intervals of the real line, fractal interpolation functions (FIFs) have since been extended to more complex domains, including self-similar fractals such as the Sierpi\'nski gasket. In this setting, FIFs are constructed to interpolate a given set of data points on the Sierpi\'nski gasket, while maintaining the fractal nature of their graphs. Their construction typically relies on iterated function systems (IFS) tailored to the geometry of the Sierpi\'nski gasket \cite{GVS1, JG, NVV}. In \cite{Jebali25b, LSV2024}, the authors investigate the fractal dimensions of FIF graphs defined over the cartesian product formed by the two Sierpiński gaskets.

Building on this framework, set-valued fractal functions naturally extend classical fractal interpolation functions by associating each input with a set rather than a single point. This generalization not only enriches the theoretical underpinnings of fractal analysis but also significantly broadens its range of applications, particularly in areas such as differential inclusions, dynamical systems, and control theory \cite{AV1, AV2, GVS3}.  The continuity of set-valued maps was studied by Aubin and Frankowska \cite{AF} while Dyn and Farkhi \cite{DF1, DFM} investigated their approximation. A foundational contribution to set-valued measure theory was made by Artstein \cite{A}, who also established the existence of the Radon-Nikodym derivative in this context. Further developments include Verma et al. \cite{MTS}, who introduced fractal interpolation for set-valued functions defined on compact intervals in $\mathbb{R}$ \cite{KBV11}. In addition, Agarwal et al \cite{AV1, AV2} examined the stability of bivariate fractal surfaces under parameter variations. Subsequently, works such as \cite{PRA1, PRA2} extended these ideas to countable data sets, constructing fractal interpolation schemes for set-valued functions and proving the existence of Borel probability measures supported on their graphs.

In this paper, we construct fractal functions arising from finite data sets on the Sierpi\'nski gasket and extend these constructions to define and investigate set-valued fractal interpolation functions on the same domain, as a self-similar fractal with rich topological and analytical structure. As part of this study, we also examined the approximation error between the original set-valued mappings and their fractal interpolants, providing quantitative bounds that reflect the precision and stability of the proposed approach. Furthermore, we establish the existence and uniqueness of a Borel probability measure that remains invariant under a suitably constructed iterated function system and whose support lies on the graph of a set-valued fractal function. The existence of such a measure provides a probabilistic perspective on the distribution of values across the graph and establishes a foundational link between fractal geometry and measure theory in a set-valued setting. Furthermore, we establish the existence and uniqueness of a Borel probability measure that remains invariant under a suitably constructed iterated function system and is supported on the graph of a set-valued fractal function. Finally, we derive upper and lower bounds for the Hausdorff dimension of these graphs, providing insight into their geometric complexity. 

In this work, we adopt the following notation.
Let $\mathbb{N},\mathbb{Z}, \text{ and } \mathbb{R}$ denote the sets of natural numbers, integers, and real numbers, respectively. The collection of all compact subsets of $\mathbb{R}$ is denoted by $\textbf{K}(\mathbb{R})$, while $\textbf{K}_c(\mathbb{R})$ represents the collection of compact convex subsets of $\mathbb{R}$. For further details of their properties, we refer to \cite{DFM, R1, RW}. The symbol $ \mathbb{S}\mathcal{G} $ refers to the Sierpi\'nski gasket.

\subsection{Hausdorff metric and Minkowski sum}

Let $(M, \rho)$ be a complete metric space. A map $f: M \to M$ is called a Lipschitz map if there exists a constant $ C \geq 0$ such that $\rho(f(x_1), f(x_2)) \leq C \rho(x_1, x_2)$ for all $x_1, x_2 \in M$. If the constant $C \in [0,1)$, the map is known as a contraction map. 
Furthermore, if each $f_j$ on $M$ is contraction map, then the system $\{M; f_1, f_2, \ldots, f_N \}$ is called an iterated function system (IFS) in $M$.  Also, if $\theta = (\theta_j), \theta_j> 0$ and $\sum_{j=1}^{N} \theta_j =1$ is the probability vector, then the system  $\{M; f_1, f_2, \ldots, f_N, \theta_1, \theta_2, \ldots, \theta_N \}$ is called the weighted iterated function system (WIFS) in $M$. For further details, refer to \cite{Fal, HP}.

\begin{definition}
Let $\textbf{K}(M)$ be the collection of all non-empty compact subsets of $M$. Suppose that $K_1, K_2 \in \textbf{K}(M)$. Then the Hausdorff metric is defined as 
$$
\text{dist}_H(K_1, K_2) = \max\{ \rho(K_1, K_2), \rho(K_2,K_1)\},
$$
where $\rho(K_1, K_2) = \sup_{k_1 \in K_1} \inf_{k_2 \in K_2} \rho(k_1, k_2)$.

Let  $\{M; f_1, f_2, \ldots, f_N \}$ be an IFS on $M$. Now, we define the Hutchinson operator $ H: \textbf{K}(M) \to \textbf{K}(M)$ by
$$
H(K) = \bigcup_{i=1}^N f_i(K).
$$
Clearly, $H$ is contraction on $\textbf{K}(M)$. By the Banach fixed point theorem, there exists a unique $A \in \textbf{K}(M)$ such that $A = H(A)$. This set $A$ is called the attractor of the IFS (see \cite{JH}). 
\end{definition}

Let $B, C, D, E\in \textbf{K}(M)$. The Hausdorff metric $\text{dist}_H$ satisfies two important properties. First, it is sub-additive with respect to the Minkowski sum: $\text{dist}_H(B+C, D+E)\leq \text{dist}_H(B, D)+ \text{dist}_H(C, E)$, where the Minkowski sum is defined by $X+Y=\{x+y\ |\ x\in X\ \text{and}\ y\in Y\}$. Also, if $B, C, D, E\in \textbf{K}_c(M)$, then $\text{dist}_H(B+C, D+E) = \text{dist}_H(B, D)+ \text{dist}_H(C, E)$. Second, it is positively homogeneous, meaning that for any scalar $\epsilon\in\mathbb{R}$, we have $\text{dist}_H(\epsilon B, \epsilon C)=|\epsilon|\text{dist}_H(B, C)$ \cite{HP, MM}.

\subsection{Fractal dimensions}

Fractal dimensions serve as fundamental tools in quantifying the complexity and scaling behavior of fractal structures. Unlike classical Euclidean dimensions, fractal dimensions capture how the detail or irregularity of a pattern varies with the scale at which it is observed, offering a more nuanced description of geometrical complexity. The estimation of fractal dimensions constitutes a significant area of research within fractal theory. The fractal dimension provides a statistical measure of complexity by examining how the amount of detail in a fractal changes with the scale at which it is measured. This concept helps reveal the inherent self-similarity and scaling behavior of fractal objects. Over the years, researchers have introduced various definitions of the fractal dimension, each suited to different contexts \cite{AV1, VSV1, AJG2023, DV1, Mz, YL}. Notable examples include the Hausdorff dimension, which is mathematically rigorous but often difficult to compute, the more practical box-counting dimension, commonly used in applications, and the packing dimension, which offers an alternative approach to measuring fractal size \cite{AV2, DGSH, GVS, Jebali25b, JG, JS, LSV2024, LS}. The spectrum of self-affine invariant measures was investigated in \cite{MP2, MP3}.

\begin{definition}
Let $(M,\rho)$ be a metric space and $N \subseteq M$. The Hausdorff dimension of $N$ is given by 
\begin{equation*}
\dim_\mathscr{H} (N) = \inf\{ \upsilon >0 : \mathscr{H}^{\upsilon} = 0 \} = \sup\{ \upsilon >0: \mathscr{H}^{\upsilon} = \infty \}
\end{equation*}
and the $\mathscr{H}^{\upsilon}(N)$ is $\upsilon$-dimensional Hausdorff measure of $N$,  defined as:
\begin{equation*}
\mathscr{H}^{\upsilon}(N) = \lim_{\omega \to 0} \mathscr{H}^{\upsilon}_{\omega} \text{ and } \mathscr{H}^{\upsilon}_{\omega} = \inf\big\{ \sum_{i=1}^{\infty} : 0 < \ |\mathcal{O}_i| \leq \omega  \text{ and } N \subset \cup_{i=1}^{\infty} \mathcal{O}_i \big\}
\end{equation*}
where, $|\mathcal{O}_i|$ represents the diameter of $\mathcal{O}_i$. The diameter of $\mathcal{O}$ is defined as:
\begin{equation*}
|\mathcal{O}| = \sup\{\rho(m,n) : m,n \in \mathcal{O} \}.
\end{equation*}
The Hausdorff dimension of a probability measure $\lambda$ is defined as 
$$
\dim_\mathscr{H}(\lambda)=\inf\{\dim_\mathscr{H} (N)\ ;\ N\ \text{is Borel and}\ \lambda(N)=1\}.
$$
\end{definition}

\begin{definition}\cite{B, P}
Let $(M,d)$ be a metric space, and let $\textbf{B}(M)$ be the set of all Borel probability measures on $M$. Then the Monge-Kantorovich metric is defined as
\begin{align*}
d_{mk} (\lambda_1,\lambda_2) =\sup_{h \in Lip(M)} \Big\{\Big|\int_{M} h d\lambda_1 -\int_{M} h d\lambda_2 \Big|\Big\},
\end{align*}
where $\lambda_1, \lambda_2 \in \textbf{B}(M)$ and $ Lip(M)$ is the collection of all Lipschitz functions on $M$ with Lipschitz constant less than and equal to $1$.  Furthermore, if $(M,d)$ is a compact (complete and separable) metric space, then $(\textbf{B}(M), d_{mk})$ is a compact (complete) metric space.
\end{definition}

\section{MAIN RESULTS}

In view of this, we study in detail the fractal interpolation and approximation of a subset of a data set of $\mathbb{S}\mathcal{G}\times \textbf{K}(\mathbb{R}) \subset\mathbb{R}^2\times \textbf{K}(\mathbb{R})$. It is noted that the metric on $\mathbb{R}^2\times \textbf{K}(\mathbb{R})$ is given as 
 $$
 d((s_1, K_1),(s_2,K_2))=\|s_1 - s_2 \|_2 + \text{dist}_H(K_1, K_2),
 $$
for all $(s_1,K_1),(s_2, K_2) \in \mathbb{R}^2\times \textbf{K}(\mathbb{R})$. Here, $\|.\|_2$ denotes the Euclidean norm on $\mathbb{R}^2$. In recent work, Verma et al. \cite{Mverma1} constructed a fractal interpolation of a data set in $\mathbb{S}\mathcal{G}\times\mathbb{R}$.

Let $\Omega_0=\{a_1, a_2,a_3\}$ be the set of vertices of an equilateral triangle $\triangle$ in $\mathbb{R}^2$. Suppose that $\Upsilon= \{1,2,3 \}$. For $j\in \Upsilon,$ define a map $\varphi_j:\triangle \rightarrow \mathbb{R}^2$ as 
 $$
 \varphi_j( s ) = \frac{1}{2}(s + a_j), ~~\forall~ s \in \triangle,
 $$
which is a contraction. Thus, $\mathbb{S}\mathcal{G}$ is the  attractor of this IFS: 
$$
\mathbb{S}\mathcal{G}= \varphi_1(\mathbb{S}\mathcal{G})\cup \varphi_2(\mathbb{S}\mathcal{G})\cup \varphi_3(\mathbb{S}\mathcal{G}).
$$
Suppose a fixed, $n\in\mathbb{N}, ~ \Upsilon^n$ denote the code space on $\Upsilon$. For $j=j_1j_2\ldots j_n \in \Upsilon^n,$ we have $\varphi_j=\varphi_{j_1} \circ \varphi_{j_2}\circ\cdots\circ \varphi_{j_n}$. So, the $n$-th stage vertex set $\Omega_n$ of $\mathbb{S}\mathcal{G}$ is given as
$$
\Omega_n=\{\varphi_j(\Omega_0):~j\in \Upsilon^n\}.
$$
As an example $\Omega_1=\{\varphi_1(\Omega_0),\varphi_2(\Omega_0),\varphi_3(\Omega_0)\},$ and is obtained as 
$$
\bigg\{\big(0,0\big),(1,0), \bigg( \frac{1}{2},\frac{\sqrt{3}}{2}\bigg),\bigg(\frac{1}{2},0\bigg),\bigg(\frac{1}{4},\frac{\sqrt{3}}{4}\bigg),\bigg(\frac{3}{4},\frac{\sqrt{3}}{4}\bigg) \bigg\}.
$$

\subsection{Vector-valued fractal approximation on the Sierpi\'nski gasket}

Given a data subset of $\Omega_n\times \textbf{K}(\mathbb{R}),$ i. e.  a function $\sigma :\Omega_n\rightarrow\textbf{K}(\mathbb{R})$ such that $\sigma(a_k)$ is a singleton for all $k\in \Upsilon$, we have a continuous set-valued function $f:\mathbb{S}\mathcal{G} \rightarrow\textbf{K}(\mathbb{R})$ such that $f\big|_{\Omega_n}= \sigma$. Primarily, our target is to construct a continuous function $f^\alpha:\mathbb{S}\mathcal{G} \rightarrow\textbf{K}(\mathbb{R})$ such that $f^\alpha$ approximates the function $f$. For this, we define an IFS $\mathcal{S}$ on $\mathbb{S}\mathcal{G} \times\textbf{K}(\mathbb{R})$ as follows:

\begin{equation}\label{IFS, SG times K(R)}
\mathcal{S}=\{\mathbb{S}\mathcal{G}\times\textbf{K}(\mathbb{R});~ \mathcal{G}_j: ~j\in \Upsilon^n\}, 
\end{equation}

where $\mathcal{G}_j:\mathbb{S}\mathcal{G} \times\textbf{K}(\mathbb{R})\rightarrow \mathbb{S}\mathcal{G} \times\textbf{K}(\mathbb{R})$ is a continuous function defined as 
$$
\mathcal{G}_j(s,K) = (\varphi_j(s), \Psi_j(s, K)), ~~ \forall ~(s, K ) \in \mathbb{S}\mathcal{G} \times\textbf{K}(\mathbb{R}) \text{ and }j \in \Upsilon^n,
$$
here $\Psi_j:\mathbb{S}\mathcal{G} \times\textbf{K}(\mathbb{R})\rightarrow\textbf{K}(\mathbb{R})$ is a continuous function satisfying
\begin{subequations}
\begin{align}
 & \text{dist}_H(\Psi_j(s,K_1),\Psi_j(s,K_2))\leq c_j \text{dist}_H(K_1,K_2),~ \text{ and } \\
& \Psi_j(a_k,f(a_k))=f(\varphi_j(a_k)), ~~\forall~ j\in \Upsilon^n, k\in \Upsilon,  \label{11a}
\end{align}
\end{subequations}
where $0< c_j < 1, \forall \ j \in \Upsilon^n$. The condition mentioned in Equation \eqref{11a} is generally referred to as end-point conditions. Recently, Gurubachan et al. \cite{GVS, GVS1, GVS3} studied fractal interpolation of a real-valued function without endpoint conditions. For convenience, we choose
\begin{align*} \label{117}
\Psi_j(s,K)=\alpha K +f(\varphi_j(s))-\alpha \Phi (s),
\end{align*}
for all $(s,K)\in \mathbb{S}\mathcal{G}\times\textbf{K}(\mathbb{R})$ and a fixed $\alpha \in (-1,1)$. The function $\Phi :\mathbb{S}\mathcal{G} \rightarrow\textbf{K}(\mathbb{R})$ be a continuous function such that $ \Phi\big|_{\Omega_0}=f\big|_{\Omega_0}$. Consider the set $C(\mathbb{S}\mathcal{G},\textbf{K}(\mathbb{R}))=\{g :\mathbb{S}\mathcal{G} \rightarrow\textbf{K}(\mathbb{R}): g \text{ is continuous}\}$, which becomes a metric space when equipped with the metric $d_\infty$ defined as:
$$
d_\infty(g,g_*)=\sup_{s\in \mathbb{S}\mathcal{G}}\text{dist}_H(g(s),g_*(s)).
$$

The following definition of the graph of a set-valued map provides an alternative representation of the graph: $\{(s,y): y \in f(s), s \in \mathbb{S}\mathcal{G}\} \subseteq \mathbb{S}\mathcal{G} \times\mathbb{R} $.
\begin{definition}
Let $f:\mathbb{S}\mathcal{G}\rightarrow \textbf{K}(\mathbb{R})$ be a set-valued map, then the graph of $f$ is defined as:
\begin{equation} \label{grph}
\mathcal{GP}(f)=\left\{(s,f(s)): s \in \mathbb{S}\mathcal{G} \right\}\subset \mathbb{S}\mathcal{G}\times \textbf{K}(\mathbb{R}).  
\end{equation} 
\end{definition}

\begin{theorem}\label{self-ref}
Let $n\in\mathbb{N},$ and let $f:\mathbb{S}\mathcal{G}\rightarrow\textbf{K}(\mathbb{R})$ be a continuous function satisfying $f\big|_{\Omega_n}= \sigma.$ Then the IFS $\mathcal{S}$ constructed in Equation \eqref{IFS, SG times K(R)}, produces a unique continuous function $f^\alpha:\mathbb{S}\mathcal{G}\rightarrow\textbf{K}(\mathbb{R})$ satisfies the self-referential equation described as 
\begin{align*}
f^\alpha(s)=f(s)+\alpha(f^\alpha- \Phi)(\varphi_j^{-1}(s)),
\end{align*}
for all $s \in \varphi_j(\mathbb{S}\mathcal{G})$ and $j\in \Upsilon^n.$ Moreover, the graph of the function $f^\alpha$ constitutes the attractor of the corresponding IFS $\mathcal{S}$ that is,
$$
\mathcal{GP}(f^\alpha)=\bigcup_{j\in \Upsilon^n}\mathcal{G}_j(\mathcal{GP}(f^\alpha)).
$$
\end{theorem}
\begin{proof}
Clearly, the set $C_*(\mathbb{S}\mathcal{G},\textbf{K}(\mathbb{R}))=\{g\in C(\mathbb{S}\mathcal{G},\textbf{K}(\mathbb{R})): g\big|_{\Omega_0}=f\big|_{\Omega_0}\}$ is a closed subset of $C(\mathbb{S}\mathcal{G},\textbf{K}(\mathbb{R}))$. Now, suppose that $g_*\in C(\mathbb{S}\mathcal{G},\textbf{K}(\mathbb{R}))$ is the limit point of $C_*(\mathbb{S}\mathcal{G},\textbf{K}(\mathbb{R}))$. Then there exists a sequence $\{g_n\}_{n\in\mathbb{N}}\subset C_*(\mathbb{S}\mathcal{G},\textbf{K}(\mathbb{R}))$ satisfying 
$$
d_\infty(g_n,g_*)\rightarrow0 ~~\text{ as  }~~n\rightarrow\infty.
$$
So, for any $\epsilon>0,$ there exists $n_0\in \mathbb{N}$ such that 
$$
d_\infty(g_n,g_*)<\epsilon, ~~\forall~n\ge n_0.
$$
For any $s \in \mathbb{S}\mathcal{G}$, we have $\text{dist}_H(g_n(s),g_*(s))<\epsilon, $ for all $n\ge n_0.$ By the definition of the Hausdorff metric $g_n(s)\subseteq (g_*(s))_\epsilon$ and $g_*(s)\subseteq (g_n(s))_\epsilon,$ for all $n\ge n_0$, where $(g_*(s))_\epsilon$ and $(g_n(s))_\epsilon$ are $\epsilon$-neighbourhoods of $g_*(s)$ and $g_n(s)$, respectively. This gives $g_*(a_k)=f(a_k),$ for all $k\in \Upsilon,$ and $g_*\in C_*(\mathbb{S}\mathcal{G},\textbf{K}(\mathbb{R}))$.
Because a closed subset of a complete metric space is itself complete, $C_*(\mathbb{S}\mathcal{G},\textbf{K}(\mathbb{R}))$ is complete. We then define the Read-Bajraktarevi\'c operator $T: C_*(\mathbb{S}\mathcal{G},\textbf{K}(\mathbb{R}))\rightarrow C_*(\mathbb{S}\mathcal{G},\textbf{K}(\mathbb{R}))$ as follows:
\begin{align}
Tg(s) = f(s)+\alpha( g(\varphi_j^{-1}(s))- \Phi(\varphi_j^{-1}(s))),
\end{align}
for all $s \in \varphi_j(\mathbb{S}\mathcal{G})$ and $j\in \Upsilon^n$. We observe that the map $T$ is indeed well defined on $C_*(\mathbb{S}\mathcal{G},\textbf{K}(\mathbb{R}))$. For $k\in \Upsilon,$ we have
\begin{align*}
Tg(\varphi_j(a_k))  &= f(\varphi_j(a_k))+\alpha g ((\varphi_j^{-1}(\varphi_j(a_k)))- \Phi(\varphi_j^{-1}(\varphi_j(a_k)))) \\
&= f(\varphi_j(a_k))+ \alpha (g(a_k)- \Phi (a_k)) \\ 
&= f(\varphi_j(a_k)).
\end{align*}
Next target is to show that $ T$ is a contraction mapping on $C_*(\mathbb{S}\mathcal{G},\textbf{K}(\mathbb{R})).$ Let $g,g_*\in C_*(\mathbb{S}\mathcal{G},\textbf{K}(\mathbb{R}))$. In view of the properties of the Hausdorff metric, we have 
\begin{align*}
d_\infty (T(g),T(g_*))& \\
=& \sup_{s \in \mathbb{S}\mathcal{G}}\text{dist}_H(g(s),g_*(s)) \\
=& \max_{j\in \Upsilon^n}\max_{s \in \varphi_j(\mathbb{S}\mathcal{G})}\text{dist}_H(g(s),g_*(s))\\
=& \max_{j\in \Upsilon^n}\max_{s \in \varphi_j(\mathbb{S}\mathcal{G})}\text{dist}_H\Big(f(s)+\alpha g(\varphi_j^{-1}(s))-\Phi(\varphi_j^{-1}(s)), f(s) + \alpha g_*(\varphi_j^{-1}(s))- \Phi(\varphi_j^{-1}(s))\Big) \\
\le& \max_{j\in \Upsilon^n}\max_{s \in \varphi_j(\mathbb{S}\mathcal{G})}\text{dist}_H\Big(\alpha g(\varphi_j^{-1}(s)),\alpha g_*(\varphi_j^{-1}(s))\Big)\\
=& \max_{j\in \Upsilon^n}\max_{s \in \varphi_j(\mathbb{S}\mathcal{G})}|\alpha|\text{dist}_H\Big(g(\varphi_j^{-1}(s)),g_*(\varphi_j^{-1}(s))\Big)\\
\le& |\alpha|\max_{s \in \mathbb{S}\mathcal{G}}\text{dist}_H\Big(g(s),g_*(s)\Big)\\
=& |\alpha| d_\infty(g,g_*).
\end{align*}
Since $|\alpha|<1$. Thus,  $T$ is a contraction on $C_*(\mathbb{S}\mathcal{G},\textbf{K}(\mathbb{R}))$. From the Banach fixed-point theorem, there is a unique set-valued continuous function $f^\alpha,$ say, such that 
$$
T(f^\alpha)=f^\alpha,
$$
that is, 
\begin{align}\label{118}
f^\alpha(s)=f(s)+\alpha(f^\alpha- \Phi)(\varphi_j^{-1}(s)),
\end{align}
for all $s \in \varphi_j(\mathbb{S}\mathcal{G})$ and $j\in \Upsilon^n$. Now, it only remains to show that $\mathcal{GP}(f^\alpha)$ is an attractor of $\mathcal{S}$. For this,

\begin{align*}
\bigcup_{j\in \Upsilon^n}\mathcal{G}_j(\mathcal{GP}(f^\alpha)) &= \bigcup_{j\in \Upsilon^n}\mathcal{G}_j\Big(\big\{(s ,f^\alpha(s)):s \in \mathbb{S}\mathcal{G} \big\}\Big)\\ 
&= \bigcup_{j\in \Upsilon^n}\Bigg\{ \bigg(\varphi_j(s),\Psi_j \Big(s,f^\alpha(s) \Big) \bigg):s \in \mathbb{S}\mathcal{G}\Bigg\}\\
&= \bigcup_{j\in \Upsilon^n}\Bigg\{ \bigg(s,\Psi_j \Big(\varphi_j^{-1}(s),f^\alpha (\varphi_j^{-1}(s) \Big) \bigg):s \in \varphi_j(\mathbb{S}\mathcal{G})\Bigg\}\\
&= \bigcup_{j\in \Upsilon^n}\Big\{(s,f^\alpha(s)):s \in \varphi_j(\mathbb{S}\mathcal{G})\Big\}=\mathcal{GP}(f^\alpha).
\end{align*}
This completes the proof.
\end{proof}

\begin{remark}
The authors \cite{RSY, RX, S} considered fractal interpolation on $\mathbb{S}\mathcal{G}$, focusing mainly on the first level, where they employed various forms (continuous, harmonic, etc.) of $\Phi$ and used different types of contraction in the IFS. However, our work extends this framework to the $n$th level by adopting standard contractions and considering $\Phi$ as a continuous function on $\mathbb{S}\mathcal{G}$.
\end{remark}

\begin{theorem}
For any $f\in C(\mathbb{S}\mathcal{G},\textbf{K}(\mathbb{R})),$ then the perturbation error is estimated as
\begin{align*}
d_\infty(f^\alpha,f)\le\frac{|\alpha|}{1-|\alpha|}d_\infty(f,\Phi).
\end{align*}
\end{theorem}
\begin{proof}
 In view of the properties of the Hausdorff metric and Theorem \ref{self-ref}, observe that
 \begin{align*}
 d_\infty (f^\alpha,f)&=\sup_{s \in \mathbb{S}\mathcal{G}}\text{dist}_H(f^\alpha(s),f(s))\\
&= \max_{j\in \Upsilon^n}\max_{s \in \varphi_j(\mathbb{S}\mathcal{G})}\text{dist}_H(f^\alpha(s),f(s))\\
&=\max_{j\in \Upsilon^n}\max_{s \in \varphi_j(\mathbb{S}\mathcal{G})}\text{dist}_H\Big(f(s)+\alpha(f^\alpha - \Phi)(\varphi_j^{-1}(s)),f(s)\Big)\\
&= \max_{j\in \Upsilon^n}\max_{s \in \varphi_j(\mathbb{S}\mathcal{G})}\text{dist}_H\Big(\alpha(f^\alpha-\Phi)(\varphi_j^{-1}(s)),\{0\}\Big)\\
&= \max_{j\in \Upsilon^n}\max_{s \in \varphi_j(\mathbb{S}\mathcal{G})}|\alpha|\text{dist}_H\Big((f^\alpha-\Phi)(\varphi_j^{-1}(s)),\{0\}\Big)\\
&\le |\alpha|\Big\{\max_{j\in \Upsilon^n}\max_{s \in \varphi_j(\mathbb{S}\mathcal{G})}\text{dist}_H\Big((f^\alpha-\Phi)(\varphi_j^{-1}(s)),\{0\}\Big)\Big\}.
\end{align*}
Since the Minkowski sum is associative, we have
\begin{align*}
d_\infty(f^\alpha,f)& \le|\alpha|\Big\{\max_{j\in \Upsilon^n}\max_{ s \in \varphi_j(\mathbb{S}\mathcal{G})}\text{dist}_H\Big(f^\alpha,\Phi(\varphi_j^{-1}(s))\Big)\Big\}.
\end{align*}
Applying the triangle inequality, we get
\begin{align*}
d_\infty(f^\alpha,f)& \le|\alpha|\Big\{\max_{j\in \Upsilon^n}\max_{s \in \varphi_j(\mathbb{S}\mathcal{G})}\text{dist}_H\Big(f^\alpha,f(\varphi_j^{-1}(s))\Big)+\\
&\quad \quad\max_{j\in \Upsilon^n}\max_{s\in \varphi_j(\mathbb{S}\mathcal{G})}\text{dist}_H\Big(f(\varphi_j^{-1}(s)),\Phi(\varphi_j^{-1}(s))\Big)\Big\}\\
&\le |\alpha|\Big(d_\infty(f^\alpha,f)+ d_\infty(f, \Phi)\Big),
\end{align*}
This implies that 
\begin{equation*}
d_\infty(f^\alpha,f)  \le \frac{|\alpha|}{1- |\alpha|} d_\infty(f, \Phi)\Big).
\end{equation*}
This completes the proof.
\end{proof}

\begin{theorem}
Define a function $T:C(\mathbb{S}\mathcal{G},\textbf{K}(\mathbb{R}))\rightarrow C(\mathbb{S}\mathcal{G},\textbf{K}(\mathbb{R}))$ by 
$$
T(f)=f^\alpha
$$
that is, the fractal perturbation of any continuous function $f$. Then $T$ is continuous on $C(\mathbb{S}\mathcal{G},\textbf{K}(\mathbb{R}))$.  
\end{theorem}
\begin{proof}
Let $f\in C(\mathbb{S}\mathcal{G},\textbf{K}(\mathbb{R}))$. Assume that $\{f_n\}_{n\in\mathbb{N}}$ is a sequence in $C(\mathbb{S}\mathcal{G},\textbf{K}(\mathbb{R}))$ such that $d_\infty(f_n,f)\rightarrow0 ~\text{  as  }~n\rightarrow \infty$.
Then, we have
\begin{align*}
d_\infty(T(f_n),T(f))&= d_\infty(f_n^\alpha,f^\alpha)\\
&= \sup_{s \in \mathbb{S}\mathcal{G}}\text{dist}_H\Big(f_n^\alpha(s),f^\alpha(s)\Big)\\
&= \max_{j\in \Upsilon^n}\max_{s \in \varphi_j(\mathbb{S}\mathcal{G})}\text{dist}_H\Big(f_n^\alpha(s),f^\alpha(s)\Big).
\end{align*}
Now, by using Theorem \ref{self-ref}, we get
\begin{align*}
d_\infty(T(f_n),T(f))&= d_\infty(f_n^\alpha,f^\alpha)\\
&= \max_{j\in \Upsilon^n}\max_{s \in \varphi_j(\mathbb{S}\mathcal{G})}\text{dist}_H\Big(f_n(s)+\alpha(f^\alpha_n- \Phi(\varphi_j^{-1}(s))), f(s)+\alpha(f^\alpha- \Phi(\varphi_j^{-1}(s)))\Big)\\
&\le \max_{j\in \Upsilon^n}\max_{s \in \varphi_j(\mathbb{S}\mathcal{G})}\text{dist}_H\Big(f_n(s),f(s)\Big)+\max_{j\in \Upsilon^n}\max_{s \in \varphi_j(\mathbb{S}\mathcal{G})}|\alpha| \text{dist}_H\Big( f^\alpha_n(\varphi_j^{-1}(s)),f^\alpha(\varphi_j^{-1}(s))\Big)\\
&\le d_\infty(f_n,f)+|\alpha| d_\infty(f_n^\alpha,f^\alpha)\\
&= d_\infty(f_n,f)+|\alpha| d_\infty(T(f_n),T(f)).
\end{align*}
This gives
$$ d_\infty(T(f_n),T(f))\le\frac{1}{1-|\alpha|} d_\infty(f_n,f). $$
\end{proof}
Since $d_\infty(f_n,f)\rightarrow 0$ as $n\rightarrow \infty,$ we have $d_\infty (T(f_n),T(f))\rightarrow0$ as $n\rightarrow\infty$. This concludes that function $T$ is continuous on $C(\mathbb{S}\mathcal{G},\textbf{K}(\mathbb{R}))$.

\subsection{Dimensional estimates and invariant measure} 

In the following, we prove that the graph of $f^\alpha$ defined in \eqref{grph} is an attractor of an IFS defined in $\mathbb{S}\mathcal{G} \times \textbf{K}_c(\mathbb{R})$. As a prelude, we state the following lemma, motivated by \cite[Proposition 1]{MF3}, due to Barnsley and Massopust.

\begin{lemma} \label{lem5.1}
Let us define a function $d_c : \mathbb{S}\mathcal{G} \times \textbf{K}_c(\mathbb{R}) \rightarrow [0, \infty)$ by
\begin{equation} \label{met-c}
d_c \big((s_1,K_1),(s_2, K_2)\big)=\|s_1 - s_2\|_2+\text{dist}_H\big(K_1 +f^\alpha(s_2), K_2+f^\alpha(s_1)\big).
\end{equation}
Then, $\big(\mathbb{S}\mathcal{G} \times \textbf{K}_c(\mathbb{R}), d_c \big)$ is a complete metric space.
\end{lemma}
 \begin{proof}
Firstly, we prove that $d_c$ is a metric of $\mathbb{S}\mathcal{G} \times \textbf{K}_c(\mathbb{R})$. For this, one can observe that $d_c \big((s_1,K_1),(s_2,K_2)\big)=d_c\big((s_2,K_2),(s_1,K_1)\big)\geq 0$. Suppose $d_c\big((s_1,K_1),(s_2,K_2)\big)=0$, then by definition,
$$
\|s_1-s_2 \|_2 +\text{dist}_H\big(K_1 +f^\alpha(s_2),K_2 +f^\alpha(s_1)\big) = 0.
$$
Since both terms are nonnegative, we must have
$$
\|s_1 - s_2 \|_2 = 0 \text{ and } \text{dist}_H\big(K_1 +f^\alpha(s_2),K_2 +f^\alpha(s_1 )\big) = 0
$$
From $\|s_1 - s_2 \|_2 = 0$, it follows that 
$$
s_1 = s_2.
$$
Substituting, $s_1 = s_2$, the Hausdorff metric term reduce to 
$$
\text{dist}_H\big(K_1 +f^\alpha(s_1),K_2 +f^\alpha(s_1)\big) = \text{dist}_H(K_1,K_2)=0.
$$
This implies that $K_1=K_2$. Hence,$(s_1,K_1)=(s_2,K_2)$.

Now, we prove that $d_c$ satisfies the triangle inequality. Take $(s_i, K_i)\in \mathbb{S}\mathcal{G} \times \textbf{K}_c(\mathbb{R})$ for $i=1,2,3.$ Then, we have
\begin{align*}
& d_c\big((s_1,K_1),(s_2,K_2)\big)\\
=& \|s_1- s_2 \|_2 + \text{dist}_H\big(K_1+f^\alpha(s_2),K_2+f^\alpha(s_1)\big)\\
=& \|s_1- s_2 \|_2+\text{dist}_H\big(K_1+f^\alpha(s_2)+K_3+f^\alpha(s_3),K_2+f^\alpha(s_1)+K_3+f^\alpha(s_3)\big)\\
\le& \bigg(\|s_1 - s_3\|_2+\|s_3 - s_2\|_2 \bigg) + \bigg(\text{dist}_H\big(K_1+f^\alpha(s_3), K_3+f^\alpha(s_1)\big)+\text{dist}_H\big(K_3+f^\alpha(s_2), K_2+f^\alpha(s_3)\big) \bigg).
\end{align*}
Hence,
$$
d_c\bigg((s_1,K_1),(s_2,K_2)\bigg)\leq d_c\bigg((s_1,K_1),(s_3,K_3)\bigg)+d_c\bigg((s_3,K_3),(s_2,K_2)\bigg).
$$
To prove the completeness, let $\{(s_n,K_n)\}$ be a Cauchy sequence in $\mathbb{S}\mathcal{G} \times \textbf{K}_c(\mathbb{R})$. For $\epsilon>0$ there is an integer $N(\epsilon)$ such that
$$
\|s_n-s_m\|_2+\text{dist}_H\big(K_n+f^\alpha(s_n), K_m+f^\alpha(s_m)\big)< \epsilon, \text{ whenever } m,n\geq N(\epsilon).
$$
Thus, $\{s_n\}$ is a Cauchy in $\mathbb{S}\mathcal{G}$, and hence converges to some $s^*\in \mathbb{S}\mathcal{G}$. Since $f^\alpha$ is continuous on the compact set $\mathbb{S}\mathcal{G}$, it is uniformly continuous. Consequently, $f^\alpha$ maps a Cauchy sequence to a Cauchy sequence; thus, the sequence $\{f^\alpha(s_n)\}$ is also a Cauchy sequence with respect to the Hausdorff metric. Therefore, it converges to $f^\alpha(s^*)\in \textbf{K}_c(\mathbb{R})$. Then,
\begin{align*}
\text{dist}_H(K_n,K_m)=& \text{dist}_H\big(K_n+f^\alpha(s_n), K_m+f^\alpha(s_m)\big)\\
\le & \text{dist}_H\big(K_n+f^\alpha(s_n),K_n+f^\alpha(s_m)\big)+\text{dist}_H\big(K_n+f^\alpha(s_m), K_m+f^\alpha(s_m)\big)\\
=& \text{dist}_H\big(f^\alpha(s_n),f^\alpha(s_m)\big)+\text{dist}_H\big(K_n+f^\alpha(s_m), K_m+f^\alpha(s_m)\big)\\
<& \frac{\epsilon}{2}+\frac{\epsilon}{2}=\epsilon.
\end{align*}
This implies that $\{K_n\}$ is a Cauchy sequence of $\textbf{K}_c(\mathbb{R})$ and so it converges to say $K^{*}\in \textbf{K}_c(\mathbb{R})$. Hence, $\{(s_n, K_n)\}$ converges to $(s^*, K^*) \in \mathbb{S}\mathcal{G} \times \textbf{K}_c(\mathbb{R}).$ This completes the proof.
\end{proof}

\begin{proposition}\label{prop5.6}
For each $j\in \Upsilon^n$, define the map $\mathcal{G}_{j}: \mathbb{S}\mathcal{G} \times \textbf{K}_c(\mathbb{R})\rightarrow \mathbb{S}\mathcal{G} \times \textbf{K}_c(\mathbb{R})$ by
$$
\mathcal{G}_{j}(s,K)=\left(\varphi_{j}(s), \alpha K + f(\varphi_{j}(s))-\alpha \Phi(s) \right).
$$ 
Then, each $\mathcal{G}_j$ is a contraction mapping with respect to the metric defined in Lemma \ref{lem5.1}, provided that $\max\big\{|\alpha|,\frac{1}{2^n} \big\}<1$.
\end{proposition}

 \begin{proof}
Let $(s_1,K_1),(s_2,K_2)\in \mathbb{S}\mathcal{G} \times \textbf{K}_c(\mathbb{R})$, then
\begin{align*}
&d_c\big(\mathcal{G}_j(s_1,K_1), \mathcal{G}_j(s_2,K_2)\big) \\
=& d_c\Big( \big(\varphi_j(s_1),\alpha K_1  + f(\varphi_j(s_1))-\alpha \Phi(s_1) \big), \big(\varphi_j(s_2),\alpha K_2 + f(\varphi_j(s_2)) - \alpha \Phi(s_2) \big) \Big) \\
=& \big\|\varphi_j(s_1)-\varphi_j(s_2)\big\|_2+\text{dist}_H\Big(\alpha K_1 + f(\varphi_j(s_1))-\alpha \Phi(s_1)+ f^\alpha(\varphi_j(s_2)), \\
&\hspace{6cm} \alpha K_2 + f(\varphi_j(s_2)) -\alpha \Phi(s_2)+f^\alpha(\varphi_j(s_1))\Big) \\
=& \big\|\varphi_j(s_1)-\varphi_j(s_2)\big\|_2+ \text{dist}_H\Big(\alpha K_1 + f(\varphi_j(s_1))-\alpha \Phi (s_1)+ f(\varphi_j(s_2))+\alpha f^\alpha(s_2)-\alpha \Phi(s_2),\\
&\hspace{6cm}\alpha K_2 + f(\varphi_j(s_2))-\alpha \Phi(s_2)+ f (\varphi_j(s_1))+\alpha f^\alpha(s_1)-\alpha \Phi(s_1) \Big)\\
=& \frac{1}{2^n} \big\|s_1- s_2\big\|_2+\text{dist}_H\Big(\alpha K_1 +\alpha f^\alpha(s_2),\alpha K_2 +\alpha f^\alpha(s_1) \Big)\\
=& \frac{1}{2^n} \big\|s_1- s_2\big\|_2+|\alpha|\text{dist}_H\Big( K_1 + f^\alpha(s_2), K_2 + f^\alpha(s_1) \Big)\\
\le& \max\bigg\{|\alpha|,\frac{1}{2^n} \bigg\}\Big(\big\|s_1- s_2\big\|_2+\text{dist}_H\Big( K_1+ f^\alpha(s_2), K_2+ f^\alpha(s_1) \Big) \Big)\\
=& \max\bigg\{|\alpha|,\frac{1}{2^n} \bigg\} d_c\big((s_1,K_1),(s_2,K_2 )\big).
\end{align*}
Since $\max\big\{|\alpha|,\frac{1}{2^n} \big\}< 1$, each $\mathcal{G}_j$ is a contraction mapping. 
\end{proof}

\begin{theorem}\label{Thm5.7}
For each $j\in \Upsilon^n$, define the maps $\mathcal{G}_{j}: \mathbb{S}\mathcal{G} \times \textbf{K}_c(\mathbb{R})\rightarrow \mathbb{S}\mathcal{G} \times \textbf{K}_c(\mathbb{R})$ by
$$
\mathcal{G}_{j}(s,K)=\left(\varphi_j(s), \alpha K + f(\varphi_j(s))-\alpha \Phi(s)\right).
$$
Then, according to the definition, the graph of $f^\alpha$ is the attractor of the IFS 
$$\left\{\mathbb{S}\mathcal{G} \times \textbf{K}_c(\mathbb{R}); \mathcal{G}_j : j \in \Upsilon^n \right \}.
$$
\end{theorem}
 
\begin{proof}
To prove this, we will use the equation and $\mathcal{S} = \underset{j\in \Upsilon^n}{\bigcup}\varphi_j(\mathcal{S})$. We have
\begin{align*}
\underset{j\in \Upsilon^n}{\bigcup}\mathcal{G}_{j}(\mathcal{GP}(f^\alpha)) 
&= \underset{j\in \Upsilon^n}{\bigcup}\big\{\mathcal{G}_{j}(s,f^\alpha(s)): s \in \mathbb{S}\mathcal{G} \big\}\\
&= \underset{j\in \Upsilon^n}{\bigcup}\big\{\big(\varphi_j(s), \alpha f^\alpha(s)+ f(\varphi_j(s))-\alpha \Phi (s)\big): s\in \mathbb{S}\mathcal{G}\big\}\\
&= \underset{j\in \Upsilon^n}{\bigcup}\big\{\left(\varphi_j(s),f^\alpha(\varphi_j(s))\right): s \in \mathbb{S}\mathcal{G}\big\}\\
&= \underset{j\in \Upsilon^n}{\bigcup}\big\{(s, f^\alpha(s)): s \in \varphi_j(\mathbb{S}\mathcal{G})\big\}\\
&= \mathcal{G}(f^\alpha).
\end{align*}
This completes the proof.
\end{proof}

\begin{remark}
Our previous and upcoming results can be generalized to the setting of metric-sum of sets following a recent work of Agrawal and Verma \cite{AV3}. However, it is worth highlighting that the Minkowski sum used here holds associativity, but the metric-sum does not hold associativity, see, for instance, Remark 2.1.9 of \cite{DFM} and Remark 2.2 of \cite{AV3}. Therefore, due to associativity, it will be very difficult to handle the proofs with metric-sum. In the future, we may do this as a separate work.
\end{remark}

For the proofs of upcoming theorems, we borrow the techniques from \cite{JS}. 
 
\begin{theorem} \label{Thm5.8}
Let $\mathcal{S} = \{\mathbb{S}\mathcal{G}\times\textbf{K}(\mathbb{R});\mathcal{G}_j:j \in \Upsilon^n \}$ be the IFS defined on $\mathbb{S}\mathcal{G}\times\textbf{K}(\mathbb{R})$ ( see Equation \ref{IFS, SG times K(R)}), and suppose that for every $(s_1, K_1),(s_2, K_2)\in \mathbb{S}\mathcal{G} \times \textbf{K}(\mathbb{R})$,  the following inequalities hold:
$$
r_jd\big((s_1,K_1),(s_2,K_2)\big) \leq d\big(\mathcal{G}_j(s_1, K_1),\mathcal{G}_j(s_2, K_2)\big) \leq R_j d\big((s_1, K_1),(s_2, K_2)\big)
$$
where $0<r_j \leq R_j <1$ for all $j\in \Upsilon^n$. Then, the Hausdorff dimension of $\mathcal{GP}$ satisfies
$$
t_*\leq \dim_\mathscr{H}(\mathcal{GP}(f^\alpha))\leq t^*,
$$ 
where $t_*$ and $t^*$ are unique solutions of the equations 
\begin{align*}\sum\limits_{j\in \Upsilon^n}r_{j}^{t^*}=1 \text{  and } \sum\limits_{j\in \Upsilon^n}R_{j}^{t^*}=1,
\end{align*} 
respectively.
\end{theorem}
\begin{proof}
For the purpose of the upper bound, we refer to \cite[Proposition 9.6]{Fal}. For the lower bound of the Hausdorff dimension of $\mathcal{GP}(f^\alpha)$, we proceed as follows.

Let $\mathbb{S}\mathcal{G}^\circ$ be the set of interior points of $\mathbb{S}\mathcal{G}$. Clearly, $\mathbb{S}\mathcal{G}^\circ$ is an open subset of $\mathbb{S}\mathcal{G}$. Set $ O =\mathbb{S}\mathcal{G}^\circ\times \textbf{K}(\mathbb{R})$, an open set in $\mathbb{S}\mathcal{G}\times \textbf{K}(\mathbb{R})$. Since for each $i=i_1i_2\ldots i_n,j=j_1j_2\ldots j_n \in \Upsilon^n ~\text{with}~ i\neq j,$ we have $\varphi_i(\mathbb{S}\mathcal{G}^\circ)$ and $\varphi_j(\mathbb{S}\mathcal{G}^\circ)$ is an open sets, and
$$
\varphi_i(\mathbb{S}\mathcal{G}^\circ)\cap \varphi_j(\mathbb{S}\mathcal{G}^\circ)=\emptyset,
$$
therefore for each $i,j\in \Upsilon^n \text{ and } i\neq j$, we have
$$
\mathcal{G}_i(O)\cap \mathcal{G}_j(O)=\emptyset.
$$
Thus,
$$
\bigcup_{j\in \Upsilon^n}\mathcal{G}_j(O)\subseteq O~\text{and}~\mathcal{G}_i(O)\cap \mathcal{G}_j(O)=\emptyset.
$$
Hence, the IFS $\mathcal{S}$ satisfies open set conditions. We have $O \cap \mathcal{GP}(f^\alpha)\neq \emptyset$, this implies that IFS $\mathcal{S}$ satisfies the strong open set condition (SOSC). Since $O \cap \mathcal{GP}(f^\alpha)\neq \emptyset$, we have an $j\in \Upsilon^n$ such that $\mathcal{GP}(f^\alpha)_j\subset O,$ and 
$$
\mathcal{GP}(f^\alpha)_j=\mathcal{G}_j(\mathcal{GP}(f^\alpha)) = \mathcal{G}_{j_{1}}\circ \mathcal{G}_{j_{2}} \circ \cdots \circ \mathcal{G}_{j_{n}}(\mathcal{GP}(f^\alpha))
$$
for $j\in \Upsilon^n$. Observe that for any $j\in \Upsilon^m$ and $k\in \mathbb{N}$, the sets $\mathcal{GP}(f^\alpha)_{j_i}$ are disjoint. In addition, the IFS $\{\mathcal{G}_{j_{i}}:j\in \Upsilon^k\}$ satisfies the hypothesis of \cite[Proposition 9.7]{Fal}. Therefore, with the notation $r_j=r_{j_{1}}r_{j_{2}}\cdots r_{j_{k}}$ we have $t_k\leq \dim_\mathscr{H}(O^*)$, where $O^*$ is an attractor of the above IFS and $\sum\limits_{j\in \Upsilon^k}r^{t_k}_{j_{i}}=1.$ Since $O^*\subset \mathcal{GP}(f^\alpha)$, $t_k\leq \dim_\mathscr{H}(O^*) \leq \dim_\mathscr{H}(\mathcal{GP}(f^\alpha)).$ Let if possible $ \dim_\mathscr{H}(\mathcal{GP}(f^\alpha))< t_*$, where $\sum\limits_{j \in \Upsilon^n}r_{j}^{t_*}=1$. Then, $t_k < t_*.$ Now, we have
\begin{align*}
r_{j}^{-t_k}=&\sum\limits_{j\in \Upsilon^k}r_{j}^{t_k} \geq  \sum\limits_{j\in \Upsilon^k}r_{j}^{\dim_\mathscr{H}(\mathcal{GP}(f^\alpha))}
 =  \sum\limits_{j\in \Upsilon^k}r_{j}^{t_*}r_{j}^{\dim_\mathscr{H}(\mathcal{GP}(f^\alpha)-t_*}\\
\geq & \sum\limits_{j\in \Upsilon^k}r_{j}^{t_*}r_{max}^{k(\dim_\mathscr{H}(\mathcal{GP}(f^\alpha)-t_*)}\\
=& r_{max}^{k(\dim_\mathscr{H}(\mathcal{GP}(f^\alpha)-t_*)},
\end{align*}
where $r_{\max}=\max\{r_j : j \in \Upsilon^n \}$. Since $r_{\max}<1$, it follows that $r_{\max}^{k(\dim_\mathscr{H}(\mathcal{GP}(f^\alpha))-t_*)} \to \infty$ as $k \to \infty$. Consequently, $r_{j}^{-t_k}$ becomes unbounded, which is a contradiction. Therefore, we conclude that $\dim_\mathscr{H}(\mathcal{GP}(f^\alpha)\geq t_*$, which establishes the desired result.
\end{proof}

\begin{remark} \label{rem1}
If the bi-Lipschitz condition mentioned in the above theorem holds in any other metric, (say $d_c$ as given in Equation \eqref{met-c}) then the conclusion will hold for the Hausdorff dimension with respect to that metric.     
\end{remark}

\begin{theorem}\label{Thm5.9}
If $f:\mathbb{S}\mathcal{G} \rightarrow \textbf{K}(\mathbb{R})$ is a set-valued Lipschitz map having the Lipschitz constant $L$ and the graph of $f$ is as defined in \eqref{grph}, then $\dim_\mathscr{H}(\mathcal{GP}(f))=\log_2(3).$
\end{theorem}
\begin{proof}
In view of \cite[Corollary 2.4]{Fal}, it will be sufficient to define a bi-Lipschitz map between $\mathbb{S}\mathcal{G}$ and $\mathcal{GP}(f)$. 
Define $\mathcal{L} :\mathbb{S}\mathcal{G}\rightarrow \mathcal{GP}(f)$ such that $\mathcal{L}(s)=(s,f(s))$. Then, we have
\begin{align}
d(\mathcal{L}(s_1) ,\mathcal{L}(s_2))&=d((s_1,f(s_1)),(s_2,f(s_2))) \nonumber \\
&= \|s_1 - s_2 \|_2+ \text{dist}_H(f(s_1),f(s_2)) \nonumber \\
&\leq \|s_1 - s_2 \|_2+L\|s_1 - s_2 \|_2\nonumber \\
&\leq (1+L) \|s - s_2 \|_2\nonumber,\\
d(\mathcal{L} (s_1) ,\mathcal{L}(s_2)&\leq (1+L)\|s_1 - s_2 \|_2\label{e6.2}
\end{align}
and 
\begin{align*}
d(\mathcal{L} (s_1),\mathcal{L}(s_2))&=d((s_1,f(s_1)),(s_2,f(s_2)) \\
&= \|s_1- s_2 \|_2+ \text{dist}_{H} (f(s_1),f(s_2)) 
\end{align*}
Since $\text{dist}_{H} (f(s_1),f(s_2)) \geq 0$, This implies that 
\begin{equation}\label{e6.3}
d(\mathcal{L} (s_1) ,\mathcal{L} (s_2)) \geq \|s_1- s_2 \|_2.  
\end{equation} 
From Equations \eqref{e6.2} and \eqref{e6.3}, we conclude that $\mathcal{L}$ is the bi-Lipschitz map. Hence, $\dim_\mathscr{H}(\mathcal{GP}(f))=\dim_\mathscr{H}(\mathbb{S}\mathcal{G})=\log_2(3)$.   
\end{proof}


The following result derived from \cite{JH, Mverma1} establishes the existence of a fractal invariant measure supported on the graph of the fractal interpolation function (FIF) \cite{B, P}. We restate the theorem here for our convenience.

\begin{theorem}
Let $\mathcal{S} = \{\mathbb{S}\mathcal{G} \times \textbf{K}_c(\mathbb{R}); \mathcal{G}_j, \theta_j : j \in \Upsilon^n \}$ be the WIFS, where $\theta_j >0$, and $\sum_{j \in \Upsilon^n} \theta_j =1$. Then there exists a unique Borel probability measure $\lambda_\theta$ supported on the graph $\mathcal{GP}(f^\alpha)$ of the $f^\alpha$ such that 
$$
\lambda_\theta = \sum_{j \in \Upsilon^n} \theta_j \lambda_\theta\circ \mathcal{G}^{-1}_j.
$$
\end{theorem}

The following result, which follows from Theorem \ref{Thm5.8}, provides a bound on the Hausdorff dimension of the graph and the associated fractal invariant measure of a set-valued map.

\begin{theorem}
Consider $f: \mathbb{S}\mathcal{G} \rightarrow \textbf{K}_c(\mathbb{R})$ is a set-valued map. If $|\alpha|< \frac{1}{2^n}$, then $\dim_\mathscr{H}(\mathcal{GP}(f^\alpha)= \log_2(3)$ and $\dim_\mathscr{H}(\lambda)\le \log_2(3),$ where $\lambda$ is the associated fractal measure and the Hausdorff dimension is w.r.t to metric $d_c$.
\end{theorem}
\begin{proof} 
Using Proposition \ref{prop5.6} for every pair $(s_1, K_1),(s_2, K_2)\in  \mathbb{S}\mathcal{G} \times \textbf{K}_c(\mathbb{R})$, we have
$$
d(\mathcal{G}_j(s_1, K_1),\mathcal{G}_j(s_2, K_2))\leq \frac{1}{2^n}d((s_1, K_1),(s_2, K_2)).
$$
Since $\sum_{n \in \mathbb{N}} \frac{1}{2^n}=1$, then from Theorem \ref{Thm5.8} and Remark \ref{rem1} we get $\dim_\mathscr{H}(\mathcal{GP}(f^\alpha))\leq \log_2(3)$. By definition of Hausdorff dimension of measure, we get $\dim_{\mathscr{H}}(\lambda)\le \log_2(3)$. This concludes the proof.
\end{proof}

\begin{theorem}\label{homeo}
For a given probability vector $\theta=(\theta_j)_{j \in \Upsilon^n}$, let $\lambda_{\theta}$ and $\nu_{\theta}$ be the invariant measures generated by the IFSs $\bigl\{ \mathbb{S} \mathcal{G} \times \textbf{K}_c(\mathbb{R}) ; \mathcal{G}_j : j \in \Upsilon^n \}$ and $\{ \mathbb{S} \mathcal{G} ; \mathcal{G}_j : j \in \Upsilon^n \},$ respectively. Let $H : \mathbb{S} \mathcal{G} \to \mathcal{GP}(f)$ be the homeomorphism defined as
\begin{equation}\label{eq8}
H(s) = (s,f(s)),   
\end{equation}
for $s \in \mathbb{S}\mathcal{G}.$ Then \(\nu_{\theta}(B) =\lambda_{\theta}(H(B)),\) for all Borel subsets $B $ of $\mathbb{S} \mathcal{G}.$
\end{theorem}
\begin{proof}
It follows similarly to \cite[Theorem 3.8]{Mverma1}, hence we skip the proof.
\end{proof}

\begin{theorem}\label{new197}
Assume that Theorem \ref{Thm5.8} holds. Then $\dim_{\mathscr{H}} \big(\lambda_{\theta}\big) \le t^*$, where $\lambda_{\theta}$ is the fractal invariant measure supported on the graph. Moreover, if $\theta_{j}= \frac{1}{2^{n \log_2(3)}}$ for all $ j \in \Upsilon^n$, then 
$$
\dim_{\mathscr{H}}\big(\lambda_{\theta}\big) \ge \log_2(3).
$$
\end{theorem}  
\begin{proof}
From \cite{C, LSV2024} and  Theorem \ref{Thm5.8}, we deduce that 
$$
\dim_{\mathscr{H}} \big(\lambda_{\theta}\big) \le t^*.
$$ 
Now, from \cite{DGSH} we know that $\dim_{\mathscr{H}} (\nu_\theta)=\log_2(3)$, for the probability vector $\theta$. Suppose, for the sake of contradiction, that $ \dim_{\mathscr{H}} \big(\lambda_{\theta}\big) < \log_2(3)$. Then by definition, there exists a set $B \subset \mathcal{GP}(f)$ such that 
$$
\dim_{\mathscr{H}}(B)< \log_2(3) \text{ and } \lambda_{\theta}(B)>0.
$$
From Theorem \ref{homeo}, we have 
$$
\lambda_{\theta}(B)=\nu_{\theta}(H^{-1}(B))>0.
$$
Moreover, by Theorem \ref{homeo}, the map
$$
H^{-1}:\mathcal{GP}(f) \to  \mathbb{S}\mathcal{G}, \quad H^{-1} (s,f(s)) = s
$$
is Lipschitz. Hence, 
$$
\dim_{\mathscr{H}} (\nu_\theta) \le \dim_{\mathscr{H}}(H^{-1}(B)) \le\dim_{\mathscr{H}}(B)< \log_2(3).
$$
which contradicts the fact that $\dim_{\mathscr{H}} (\nu_\theta) =\log_2(3)$. This establishes the claim.
 \end{proof}

 \begin{remark}
The above results for the dimension of measures and graphs can be done for Hausdorff, lower, and $L^q$-dimensions of these invariant measures using some new results of \cite{VAD, VAM, VP1}.
\end{remark}
\begin{remark}
We may prove that the set of set-valued functions with prescribed fixed dimension is dense in $C(\mathbb{S}\mathcal{G}, K_c(\mathbb{R}))$, so it is expected to construct such a dimension-preserving close function using the fractal function constructed herein.
The dimension-preserving approximation introduced by Verma and Massopust \cite{VM1} is a new and interesting concept; we will aim to explore more of this for set-valued functions on fractal domains following the work of Agrawal and Verma \cite{AV3} on set-valued dimension-preserving aspects.
 \end{remark}

\begin{theorem}\label{th3.7}
Let $\textbf{B}(\mathbb{S}\mathcal{G} \times \textbf{K}_c(\mathbb{R}))$ be the set of Borel probability measure on $\mathbb{S}\mathcal{G} \times \textbf{K}_c(\mathbb{R})$  and $\{\mathbb{S}\mathcal{G} \times \textbf{K}_c(\mathbb{R}); \mathcal{G}_j, \theta_{j} : j\in \Upsilon^n \}$ be a weighted IFS as defined above, corresponding to $\alpha$ used in the construction. Then, the map $ \Delta :(-1,1)\to \mathcal{B}(\mathbb{S}\mathcal{G} \times \textbf{K}_c(\mathbb{R}))$ defined by 
 $\Delta (\alpha) = \lambda_{\theta}^{\alpha},$ where $ \lambda_{\theta}^{\alpha}$ is the associated fractal measure, is continuous.
\end{theorem}
\begin{proof}
Let $\{\alpha_n\}_{n=1}^\infty$ be the sequence in $(-1,1)$ such that $\alpha_n\to \alpha \in (-1,1)$ as $n\to\infty$. Now,
\begin{align*}
d_{mk}(\Delta(&\alpha_n),\Delta(\alpha))\\
&=d_{mk}(\lambda_{\theta}^{\alpha_n},\lambda_{\theta}^{\alpha}) \\
&=\sup_{Lip(g)\leq1}\Big|\int g(s,K) d\lambda_{\theta}^{\alpha_n} (s,K)-\int g(s,K)d\lambda_{\theta}^{\alpha}(s,K)\Big| \\
&=\sup_{ Lip(g)\leq 1 } \Big| \int g(s,K) d \Big[ \sum_{j \in \Upsilon^n} \theta_{j} \lambda_{\theta}^{\alpha_n} \circ (\mathcal{G}_{j}^{\alpha_n})^{-1}\Big](s,K) -\int g(s,K) d \Big[\sum_{j\in \Upsilon^n} \theta_{j} \lambda_{\theta}^{\alpha} \circ (\mathcal{G}_{j}^{\alpha})^{-1} \Big](s,K) \Big| \\
&=\sup_{Lip(g)\leq1}\Big|\sum_{j \in \Upsilon^n}\theta_{j}\int g\circ \mathcal{G}_{j}^{\alpha_n}(s,K)d\lambda_{\theta}^{\alpha_n}(s,K)-\sum_{j\in \Upsilon^n}\theta_{j} \int g\circ\mathcal{G}_{j}^{\alpha}(s,K) d \lambda_{\theta}^{\alpha}(s,K)\Big| \\
&=\sup_{Lip(g)\leq1}\Big|\sum_{j\in \Upsilon^n}\theta_{j}\Big[ \int g\circ \mathcal{G}_{j}^{\alpha_n}(s,K)d\lambda_{\theta}^{\alpha_n}(s,K) -\int g\circ \mathcal{G}_{j}^{\alpha}(s,K)d\lambda_{\theta}^{\alpha}(s,K) \\
&\hspace{1cm} -\int g\circ \mathcal{G}_{j}^{\alpha}(s,K)d\lambda_{\theta}^{\alpha_n}(s,K)+ \int g\circ \mathcal{G}_{j}^{\alpha}(s,K)d\lambda_{\theta}^{\alpha_n}(s,K) \Big] \Big| \\
&=\sup_{Lip(g)\leq1}\Big|\sum_{j\in \Upsilon^n}\theta_{j}\Big[\int( g\circ \mathcal{G}_{j}^{\alpha_n}(s,K) -g\circ \mathcal{G}_{j}^{\alpha})(s,K)d\lambda_{\theta}^{\alpha_n}(s,K)\\
&\hspace{1cm} +\int g\circ \mathcal{G}_{j}^{\alpha}(s,K)d(\lambda_{\theta}^{\alpha_n}(s,K) -\lambda_{\theta}^{\alpha})(s,K) \Big]\Big|. 
\end{align*}
Thus, we get the following inequality
\begin{align}\label{E3}
d_{mk}(\Delta(\alpha_n),\Delta(\alpha)) &\leq \sup_{Lip(g)\leq1}\Big|\sum_{j\in \Upsilon^n}\theta_{j}\int( g\circ \mathcal{G}_{j}^{\alpha_n}(s,K)-g\circ \mathcal{G}_{j}^{\alpha})(s,K)d\lambda_{\theta}^{\alpha_n}(s,K)\Big| \nonumber \\
&\hspace{1cm}+ \sup_{Lip(g)\leq1}\Big|\sum_{j \in \Upsilon^n}\theta_{j}\int g\circ \mathcal{G}_{j}^{\alpha}(s,K)d(\lambda_{\theta}^{\alpha_n}-\lambda_{\theta}^{\alpha})(s,K)\Big|.  
\end{align}
Because $g$ is Lipschitz with constant $1$, the first term in \eqref{E3} is
\begin{align*}
\sup_{Lip(g)\leq1}\Big|\sum_{j \in \Upsilon^n}\theta_{j}\int( g &\circ \mathcal{G}_{j}^{\alpha_n}(s,K) -g\circ \mathcal{G}_{j}^{\alpha}(s,K))d\lambda_{\theta}^{\alpha_n}(s,K)\Big|\\
&\leq\sup_{Lip(g)\leq1}\sum_{j \in \Upsilon^n}\theta_{j}\int|g\circ \mathcal{G}_{j}^{\alpha_n}(s,K)-g\circ \mathcal{G}_{j}^{\alpha}(s,K)|d\lambda_{\theta}^{\alpha_n}(s,K)\\
&\leq\sum_{j \in \Upsilon^n}\theta_{j} \int d\big(\mathcal{G}_{j}^{\alpha_n}(s,K), \mathcal{G}_{j}^{\alpha}(s,K) \big) d\lambda_{\theta}^{\alpha_n}(s,K)\\
 &\leq \sum_{j \in \Upsilon^n}\theta_{j} \sup_{(s,K) \in \mathbb{S}\mathcal{G} \times \textbf{K}_c(\mathbb{R})} d\big(\mathcal{G}_{j}^{\alpha_n}(s,K), \mathcal{G}_{j}^{\alpha}(s,K) \big) \int d\lambda_{\theta}^{\alpha_n}(s,K) \\
 &\leq\max_{j \in \Upsilon^n} \sup_{(s,K) \in \mathbb{S}\mathcal{G} \times \textbf{K}_c(\mathbb{R})} d\big(\mathcal{G}_{j}^{\alpha_n}(s,K), \mathcal{G}_{j}^{\alpha}(s,K) \big) \sum_{j \in \Upsilon^n}\theta_{j}\\
 &= \max_{j \in \Upsilon^n} \sup_{(s,K) \in \mathbb{S}\mathcal{G} \times \textbf{K}_c(\mathbb{R})} d\big(\mathcal{G}_{j}^{\alpha_n}(s,K), \mathcal{G}_{j}^{\alpha}(s,K) \big).
\end{align*}
The expression $\sup_{(s,K) \in \mathbb{S}\mathcal{G} \times \textbf{K}_c(\mathbb{R})} d\big(\mathcal{G}_{j}^{\alpha_n}(s,K), \mathcal{G}_{j}^{\alpha}(s,K) \big)$ can be expanded as 

\begin{align*}
\sup_{(s,K) \in \mathbb{S}\mathcal{G} \times \textbf{K}_c(\mathbb{R})}& d\big(\mathcal{G}_{j}^{\alpha_n}(s,K), \mathcal{G}_{j}^{\alpha}(s,K) \big) \\
&=\sup_{(s,K) \in \mathbb{S}\mathcal{G} \times \textbf{K}_c(\mathbb{R})} d\big(\mathcal{G}_{j}^{\alpha_n}(s,K), \mathcal{G}_{j}^{\alpha}(s,K) \big)\\
&= \sup_{(s,K) \in \mathbb{S}\mathcal{G} \times \textbf{K}_c(\mathbb{R})} d\big(\mathcal{G}_{j}^{\alpha_n}(s,K), \mathcal{G}_{j}^{\alpha}(s,K) \big)   \\
&=\sup_{(s,K) \in \mathbb{S}\mathcal{G} \times \textbf{K}_c(\mathbb{R})} d\Big( \big(\varphi_j(s), \alpha_n K + f(\varphi_j(s)) -\alpha_n \Phi(s) \big), \big(\varphi_j(s), \alpha K + f(\varphi_j(s)) - \alpha \Phi(s) \big)\Big) \\
&=\sup_{(s,K) \in \mathbb{S}\mathcal{G} \times \textbf{K}_c(\mathbb{R})}\Big[ \|\varphi_j(s) - \varphi_j(s)\|_2 + \text{dist}_H \Big( \alpha_n K + f(\varphi_j(s)) -\alpha_n \Phi(s), \\
&\hspace{1cm} \alpha K + f(\varphi_j(s)) - \alpha \Phi(s) \Big)\Big].
\end{align*}
Now, by using the property of the Hausdorff metric, we get
\begin{align*}
\sup_{(s,K) \in \mathbb{S}\mathcal{G} \times \textbf{K}_c(\mathbb{R})} d\big(\mathcal{G}_{j}^{\alpha_n}(s,K), \mathcal{G}_{j}^{\alpha}(s,K) \big) =\sup_{(s,K) \in \mathbb{S}\mathcal{G} \times \textbf{K}_c(\mathbb{R})}\Big[  \text{dist}_H \Big( \alpha_n K -\alpha_n \Phi(s), \alpha K - \alpha \Phi(s) \Big)\Big] \\   
\end{align*}
Again, Since $K$ is compact set and $\Phi$ is continuous function on $\mathbb{S}\mathcal{G}$, we have
\begin{align*}
\sup_{(s,K) \in \mathbb{S}\mathcal{G} \times \textbf{K}_c(\mathbb{R})} d\big(\mathcal{G}_{j}^{\alpha_n}(s,K), \mathcal{G}_{j}^{\alpha}(s,K) \big) 
&\leq \sup_{(s,K) \in \mathbb{S}\mathcal{G} \times \textbf{K}_c(\mathbb{R})}\Big[ |\alpha_n- \alpha| \text{diam}(K) + |\alpha_n- \alpha|\sup_{s \in \mathbb{S}\mathcal{G}}(\Phi) \Big] \\ 
&= \sup_{(s,K) \in \mathbb{S}\mathcal{G} \times \textbf{K}_c(\mathbb{R})}\Big[ |\alpha_n- \alpha| (\text{diam}(K) +\sup_{s \in \mathbb{S}\mathcal{G}}(\Phi)) \Big].
\end{align*}

Further, $g$ is the Lipschitz function with the Lipschitz constant $1$, we have
\begin{align*}
|g\circ \mathcal{G}_{j}^{\alpha}(s_1,K_1)-g\circ \mathcal{G}_{j}^{\alpha}(s_2,K_2)|
&\leq d(\mathcal{G}_{j}^{\alpha}(s_1,K_1),\mathcal{G}_{j}^{\alpha}(s_2,K_2)) \\
&\leq\max\bigg\{|\alpha|, \frac{1}{2^n} \bigg\}d((s_1,K_1),(s_2,K_2)).
\end{align*}

Consequently, $g\circ \mathcal{G}_{j}^{\alpha}$ is a Lipschitz function with the Lipschitz constant equal to $\max\big\{|\alpha|, \frac{1}{2^n} \big\}$, we obtain

\begin{align*}
\sup_{Lip(g)\leq1}\Big|\sum_{j \in \Upsilon^n}\theta_{j}\int & g \circ \mathcal{G}_{j}^{\alpha}(s,K)d(\lambda_{\theta}^{\alpha_n}-\lambda_{\theta}^{\alpha})(s,K)\Big| \\
&=\sum_{j\in \Upsilon^n}\theta_{j}\Big[\sup_{Lip(g)\leq1}\Big|\int g\circ \mathcal{G}_{j}^{\alpha}(s,K)d(\lambda_{\theta}^{\alpha_n}-\lambda_{\theta}^{\alpha})(s,K)\Big|\Big] \\
&=\sum_{j\in \Upsilon^n}\theta_{j}\max\Big\{|\alpha|, \frac{1}{2^n}\Big\}\Big[ \sup_{Lip(g)\leq1}\Big|\int\frac{1}{\max\{|\alpha|, \frac{1}{2^n}\}} g\circ \mathcal{G}_{j}^{\alpha}(s,K)d(\lambda_{\theta}^{\alpha_n}-\lambda_{\theta}^{\alpha})(s,K)\Big|\Big]\\
&=\sum_{j\in \Upsilon^n}\theta_{j}\max\Big\{|\alpha|,\frac{1}{2^n} \Big\} d_{mk}(\lambda_{\theta}^{\alpha_n},\lambda_{\theta}^{\alpha})(s,K)\\
&=\sum_{j\in \Upsilon^n}\theta_{j}\max\Big\{|\alpha|,\frac{1}{2^n} \Big\}d_{mk}(\Delta(\alpha_n),\Delta(\alpha)).\\
\end{align*}
Now, from the equation \eqref{E3}, we get
\begin{align*}
d_{mk}(\Delta(\alpha_n),\Delta(\alpha)) &\leq \sup_{(s,K) \in \mathbb{S}\mathcal{G} \times \textbf{K}_c(\mathbb{R})}\Big[ |\alpha_n- \alpha| (\text{diam}(K) +\sup_{s \in \mathbb{S}\mathcal{G}}(\Phi)) \Big] \\
&\hspace{1cm} + \sum_{j\in\Upsilon^n}\theta_{j} \max \Big\{|\alpha|, \frac{1}{2^n} \Big\}d_{mk}(\Delta(\alpha_n),\Delta(\alpha)).
\end{align*}
This gives
\begin{align*}
\Big[1-\sum_{j\in \Upsilon^n}\theta_{j} \max\Big\{|\alpha|, \frac{1}{2^n} \Big\}\Big] d_{mk}(\Delta(\alpha_n),\Delta(\alpha)) 
&\leq \sup_{(s,K) \in \mathbb{S}\mathcal{G} \times \textbf{K}_c(\mathbb{R})}\Big[ |\alpha_n-\alpha| (\text{diam}(K) +\sup_{s \in \mathbb{S}\mathcal{G}}(\Phi)) \Big].
\end{align*} 
Since, $0<\sum\limits_{j\in \Upsilon^n}\theta_{j}\max\Big\{|\alpha|,\frac{1}{2^n}\Big\}<1$, we get  
\begin{align*}
 d_{mk}(\Delta(\alpha_n),\Delta(\alpha)) &\leq   \frac{\sup_{(s,K) \in \mathbb{S}\mathcal{G} \times \textbf{K}_c(\mathbb{R})}\Big[ |\alpha_n-\alpha| (\text{diam}(K) +\sup_{s \in \mathbb{S}\mathcal{G}}(\Phi)) \Big]}{\Big[1-\sum_{j\in \Upsilon^n}\theta_{j} \max\Big\{|\alpha|,\frac{1}{2^n} \Big\}\Big]}.
\end{align*}

Since, $\mathbb{S}\mathcal{G}$ and $K$ are compact sets, and the function $\Phi$ is continuous on $\mathbb{S}\mathcal{G}$, it follows that $\sup_{s \in \mathbb{S}\mathcal{G}}(\Phi)$ and $\text{diam}(K)$ are finite. Moreover, $\alpha_n \to \alpha$ implies $|\alpha_n- \alpha|\to 0$. Hence, the function $\Delta$ is continuous on $(-1,1)$.
\end{proof}

\section*{Future aspects and closing remarks}

In this study, we introduced a framework for constructing set-valued fractal interpolation functions on the Sierpi\'nski gasket. By extending classical interpolation to the fractal domain, we derived explicit error bounds that quantify the approximation quality and stability of the proposed methods. We also established the existence and uniqueness of a Borel probability measure invariant under an appropriately defined iterated function system, supported on the graph of a set-valued fractal function. This result connects fractal geometry with measure theory and provides a probabilistic interpretation of value distribution. Furthermore, we derived upper and lower bounds for the Hausdorff dimension of the graphs, providing insight into their geometric complexity. We believe that our constructed set-valued fractal functions in fractal domains will find potential future applications in computer-aided geometric design (CAGD), image compression, geometric modeling, the animation industry, convex analysis, and morphology \cite{DFM, R1, RW}, particularly in contexts requiring set-valued approximation techniques. 

Motivated by Fraser's work \cite{Fraser} and recent results of Verma et al. \cite{DV1, DV2, DV3} on the dimension theory of self-similar measures, a natural direction for future research is to investigate the lower Assouad dimension, Hausdorff dimension, and $L^q$ dimensions of the invariant measures associated with our set-valued fractal functions. Such analysis could provide deeper insight into their fine-scale structure and scaling properties.

\section*{Acknowledgements}
The first author would like to thank the 2nd Workshop on Fractal Geometry and Related Fields (https://fgrf2.iiita.ac.in/), organized by IIITA from April 5 to 7, 2024.

\section*{Data Availability}
Data Availability: The paper does not have associated data.

\section*{Declarations}

Competing Interests: The authors declare that they have no competing interests.

\bibliographystyle{amsplain}

\end{document}